\documentclass[11pt, a4paper]{amsart}

\usepackage[a4paper, margin=2.5cm]{geometry}

\usepackage{amssymb}
\usepackage{paralist}

\usepackage[
    colorlinks=true,
    linkcolor=blue,
    citecolor=blue,
    urlcolor=blue,
    pdftitle={Perron-Bremermann Envelopes for Banach Lattice-Valued Functions},
    pdfauthor={Umutcan Erdur and Nihat Gokhan Gogus},
    pdfkeywords={Vector-valued functions, Banach lattices, plurisubharmonic functions, Dirichlet problem}
]{hyperref}

\theoremstyle{plain}
\newtheorem{theorem}{Theorem}[section]

\newtheorem{lemma}[theorem]{Lemma}
\newtheorem{proposition}[theorem]{Proposition}

\theoremstyle{definition}
\newtheorem{definition}[theorem]{Definition}
\newtheorem{remark}[theorem]{Remark}

\numberwithin{equation}{section}

\begin{document}

\title[Perron-Bremermann Envelopes]{Perron-Bremermann Envelopes for Banach Lattice-Valued Functions}

\author{Umutcan Erdur}
\address{Faculty of Engineering and Natural Sciences, Istanbul Bilgi University, 34060 Istanbul, Turkey}
\email{umutcan.erdur@bilgi.edu.tr}

\author{N\.{i}hat G\"{o}khan G\"{o}\u{g}\"{u}\c{s}}
\address{Faculty of Engineering and Natural Sciences, Sabanci University, 34956 Istanbul, Turkey}
\email{nggogus@sabanciuniv.edu}

\subjclass[2020]{Primary 46E40; Secondary 32U05, 46B42, 46G10.}
\keywords{Vector-valued functions, Banach lattices, plurisubharmonic functions, Dirichlet problem.}
\thanks{This research is supported by a T\"{U}B\.{I}TAK grant under grant number 123F356.}

\begin{abstract}
The generalized solutions of the homogeneous complex Dirichlet problem in a bounded domain in $\mathbb{C}^n$ are maximal plurisubharmonic. It is also well-known that Perron-Bremermann envelopes, which are upper envelopes of plurisubharmonic functions bounded above not exceeding the boundary data, give the generalized solution. In this paper, we introduce plurisubharmonicity for Banach lattice-valued functions and then consider the upper envelopes of such functions. On a bounded hyperconvex domain, we prove that if the target space is a Dedekind complete Banach lattice whose positive order continuous functionals separate points, then the Perron--Bremermann envelope for order- and norm-continuous boundary data is maximal plurisubharmonic and attains the prescribed boundary values on the Shilov boundary.
\end{abstract}

\maketitle

\section{Introduction}

\subsection{Motivation and Historical Background}\label{sec:motivation}

The complex Dirichlet problem for the homogeneous complex Monge-Ampère (HCMA) operator is a cornerstone of modern complex geometry and pluripotential theory. In its simplest form, it asks for a plurisubharmonic (psh) function $u$ such that
\begin{align*}
    (dd^c u)^n=0 \quad \text{in } \Omega,\qquad u=\varphi \quad \text{on } \partial\Omega,
\end{align*}
where $\Omega$ is a domain in ${\mathbb{C}}^n$ and $(dd^c u)^n$ is the complex Monge-Ampère measure corresponding to $u$. The HCMA equation is essentially the complex-analytic version of the Laplace equation $\Delta u=0$, but the Monge-Ampère operator $(dd^c \cdot)^n$ is highly nonlinear. It has profound applications in Kähler metrics and algebraic geometry. 

In the study of HCMA, the Perron solution (also known as the Perron-Bremermann envelope) is defined on $\overline{\Omega}$ as the upper semicontinuous regularization $u^*$ of
\begin{align*}
    u(z)=\sup\left\{v(z):v\in psh(\Omega),\,\limsup_{\Omega\ni \zeta\to\xi}v(\zeta)\leq \varphi(\xi),\xi\in\partial\Omega\right\}.
\end{align*}
Finding and studying these solutions is critical for several reasons. If a given complex Dirichlet problem admits a solution, the function $u^*$ is a solution to the problem. One cannot expect classical smooth solutions, even with smooth boundary data. The Perron method provides a canonical candidate for a solution even when standard PDE methods fail to produce a smooth result. Another point is that Perron solutions are maximal plurisubharmonic functions. Just as harmonic functions are the ``best'' functions in classical potential theory (minimizing Dirichlet energy), maximal plurisubharmonic functions are the extremal elements in complex analysis. Finally, the Perron solution is used in finding the pluricomplex Green's function, which is essential for measuring the ``capacity'' of sets and understanding polynomial approximation in ${\mathbb{C}}^n$. One can consult Klimek's monograph \cite{Klimek} for pluripotential theory. The HCMA operator has evolved in many directions since the seminal work of Bedford and Taylor \cite{BT76}. 

Most of the existing work is related to the Laplacian operator for matrix, Banach lattice-, or Banach space-valued functions.
Coifman and Semmes \cite{COSE} considered the following matrix-valued Dirichlet problem of finding a function $P$ satisfying
\begin{equation*}\label{Dir_prob_matrix}
\sum_{i=1}^{d}\Bar{\partial}_{i}\big(P^{-1}\partial_{i}P\big)=0 \text{ on } \Omega, \quad P=\omega \text{ on } \partial \Omega,
\end{equation*}
where $\omega$ is a continuous function with $n\times n$ positive definite matrix values. They showed that a Perron-like solution exists for norm-valued functions on a Dirichlet regular domain in ${\mathbb{C}}^d$. Lempert \cite{LE} studied a similar problem for planar domains and provided further information about the solutions.

Arendt \cite{AR} generalized the notion of harmonicity for functions with values in a real Banach space $\mathcal{E}$ and characterized harmonicity for norm-bounded functions. In the same paper, the author also proved that the Dirichlet problem of finding a harmonic function $u:\Omega\to\mathcal{E}$ continuous on the closure of $\Omega$ that satisfies $u\vert_{\partial\Omega}=\varphi$, where $\varphi:\partial\Omega\to\mathcal{E}$ is continuous, has a unique solution whenever the bounded open set $\Omega$ is Dirichlet regular. Arendt, Bernhard and Kreuter \cite{AR2} further obtained a necessary and sufficient condition for the harmonicity of $\mathcal{E}$-valued functions.

Kreuter \cite{KR} demonstrated that a generalized Dirichlet problem on a bounded open set $\Omega\subset\mathbb{R}^n$ with $\mathcal{E}$-valued continuous boundary data $\varphi$ has a unique solution. Kreuter also obtained a Perron method of solution via envelopes of continuous sub- and supersolutions for the same generalized Dirichlet problem in the Banach lattice setting.

While the scalar theory is well-established, there is growing interest in extending the machinery of pluripotential theory to functions taking values in more general algebraic structures. The motivation for studying the HCMA equation for functions taking values in a Riesz space (specifically, a Dedekind complete Banach lattice) is as follows. In Kähler geometry, the space of all Kähler metrics on a manifold is an infinite-dimensional manifold. Geodesics in this space are exactly the solutions to the HCMA equation. By working in a Riesz space, we provide a rigorous framework for these ``points'' in the space of metrics to behave like coordinates in a lattice. 

The natural environment for such a generalization is a Riesz space $\mathcal{E}$. To maintain the essential features of pluripotential theory---specifically the Perron-Bremermann method---the space $\mathcal{E}$ must satisfy the property of Dedekind completeness. This ensures that every subset of $\mathcal{E}$ that is bounded above has a least upper bound. In the context of Banach lattices, this completeness allows us to define the ``envelope'' of a family of subsolutions as a well-defined $\mathcal{E}$-valued function. However, moving from $\mathbb{R}$ to a Dedekind complete Banach lattice introduces significant technical challenges. Most notably, the relationship between order convergence and norm convergence becomes non-trivial. 

In this paper, we seek to construct Perron solutions for boundary data $\varphi:\partial\Omega\to\mathcal{E}$, where $\mathcal{E}$ is a Dedekind complete Banach lattice whose positive order continuous functionals separate points. The main theorem of the paper, Theorem \ref{thm:Perron env}, establishes this. Our primary focus in Section \ref{Sec:PSH FUNCS} is to define a robust notion of $\mathcal{E}$-valued plurisubharmonicity that respects the lattice order. For that purpose, Section \ref{Sec:Semi-cont} establishes the notion of order upper semicontinuous functions and their properties. Various integration concepts needed in the subsequent sections are discussed in Section \ref{Sec: Integration}. Proposition \ref{prop_sup_psh} shows that the supremum in $\mathcal{E}$ of plurisubharmonic functions is again plurisubharmonic after regularization. Theorem \ref{upper_env_psh} states that the supremum in $\mathcal{E}$ of all plurisubharmonic functions not exceeding an order upper semicontinuous function on the closure of a bounded domain is plurisubharmonic.

In order to avoid trivial cases, we assume throughout that all metric spaces are nonempty and that all Riesz spaces are nonzero. Throughout the paper, we refer to Aliprantis and Burkinshaw \cite{AB} as our main reference on Riesz spaces and linear functionals, and Diestel and Uhl \cite{DU} as our main reference on vector measures and integration theory. With regard to classical potential and pluripotential theory, we follow the monograph by Klimek \cite{Klimek}. 

\subsection{Basics}\label{Sec:Main}

Let $\mathcal{E}$ be a Riesz space with the order relation $\preceq$. We will use $\curlyvee$, $\curlywedge$ for the supremum and infimum operations on $\mathcal{E}$, respectively, and $\mathcal{E}^+=\{x\in\mathcal{E}:x\succeq0\}$.    

Whenever a net $\{x_i\}_{i\in\mathcal{I}}$ in $\mathcal{E}$ decreases monotonically with respect to the given order $\preceq$, we write $x_i\downarrow$. The notation $x_i\downarrow x$ means that $x_i\downarrow$, the infimum of the set $\{x_i:i\in\mathcal{I}\}$ exists in $\mathcal{E}$ and $x=\curlywedge\{x_i:i\in\mathcal{I}\}$. Similarly, we define the notations $x_i\uparrow$ and $x_i\uparrow x$. In \cite{Abr-Sir}, the authors studied the following two modes of order convergence:

\begin{definition}
Let $\mathcal{E}$ be a Riesz space. 
\begin{compactenum}[\itshape (i)]
    \item A net $\{x_i\}_{i\in\mathcal{I}}$ in $\mathcal{E}$ is said to be \emph{1-order convergent} to a vector $x\in\mathcal{E}$ if there exist a net $\{y_i\}_{i\in\mathcal{I}}$ (with the same index set $\mathcal{I}$) and some index $i_0\in\mathcal{I}$ such that $y_i\downarrow 0$ and $\vert x_i-x\vert\preceq y_i$ for all indices $i\geq i_0$.
    \item A net $\{x_i\}_{i\in\mathcal{I}}$ in $\mathcal{E}$ is said to be \emph{2-order convergent} to a vector $x\in\mathcal{E}$ if there exists a net $\{y_j\}_{j\in\mathcal{J}}$ such that $y_j\downarrow 0$ and for every $j\in\mathcal{J}$ there exists some $i_0\in\mathcal{I}$ such that $\vert x_i-x\vert\preceq y_j$ for all indices $i\geq i_0$.
\end{compactenum}
\end{definition}

Abramovich and Sirotkin \cite{Abr-Sir} showed that whenever $\mathcal{E}$ is Dedekind complete, these modes of order convergence are equivalent. Hence, we will use the term ``order convergence'' in place of these two modes of order convergence whenever a Riesz space is Dedekind complete. In such a case, we write $x_i\xrightarrow[\text{}]{\text{o}}x$ or $o$-$\lim_ix_i=x$ and we say that $x$ is the order limit of $\{x_i\}$.

Let $M$ be a metric space. We denote by $C(M)$ the space of continuous real-valued functions on $M$, and by $C(M,\mathcal{E})$ the space of continuous functions $u:M\to\mathcal{E}$.

If $\mathcal{E}$ is a normed Riesz space, we denote the norm on $\mathcal{E}$ by $\|\cdot\|$, the continuous dual of $\mathcal{E}$ by $\mathcal{E}'$ and the cone of positive functionals on $\mathcal{E}$ by $\mathcal{E}'_+$. A functional $x'\in\mathcal{E}'_+$ is said to be \textit{order continuous} if for every nonempty upward directed set $A$ in $\mathcal{E}$ with $\curlyvee A$ in $\mathcal{E}$, $x'(\curlyvee A)=\sup\{x'(x):x\in A\}$. We denote by $\mathcal{E}'_{n,+}$ the cone of positive order continuous functionals on $\mathcal{E}$. For a Dedekind complete Banach lattice $\mathcal{E}$ whose positive order continuous functionals separate points, positive order continuous functionals determine the order on $\mathcal{E}$. $\ell^\infty(I)$ where $I$ is a nonempty set, $L^\infty(\mu)$ with $\sigma$-finite measure $\mu$, and $C(K)$ the space of real valued continuous functions on a Hyperstonian topological space $K$ are well known examples to Dedekind complete Banach lattices whose positive order continuous functionals separate points.

A Banach lattice $\mathcal{E}$ is said to have order continuous norm $\|\cdot\|$ if for any given nonempty downward directed set $A\subset\mathcal{E}$ with $\curlywedge A=0$, $\inf_{x\in A}\|x\|=0$. For example, $L^p(\mu)$, $\ell^p$ ($1\leq p<\infty$), $c_0$, $KB$-spaces, and in particular reflexive Banach lattices are Dedekind complete Banach lattices with order continuous norms. Banach lattices with order continuous norms form a class of Dedekind complete Banach lattices whose positive order continuous functionals separate points. 

\section{Semicontinuity of Riesz Space-Valued Functions}\label{Sec:Semi-cont}

Recall that a function $u$ from a topological space $X$ to $\mathbb{R}$ is upper semicontinuous at a point $p\in X$ if given $\varepsilon>0$, we can find a neighborhood $U$ of $p$ such that $u(x)<u(p)+\varepsilon$ for every $x\in U$. This is of course equivalent to 
\begin{align*}
    \limsup_{x\to p} u(x)=\inf_U\sup_{x\in U}u(x)\leq u(p),
\end{align*}
where the infimum is over all neighborhoods of $p$. Semicontinuous functions appear in the definition of (pluri)subharmonic functions. By a suitable adaptation, Erdur and Göğüş \cite{EG} introduced order semicontinuity for functions with values in a Dedekind complete Riesz space. We should remark that Ercan and Wickstead \cite{EW} introduced semicontinuity for Banach lattice-valued functions, and later van der Walt \cite{vanderWalt} further investigated semicontinuity for Banach lattice-valued functions. The approach to semicontinuity for Riesz space-valued functions developed in \cite{EG} is slightly different from those in \cite{EW} and \cite{vanderWalt} as the authors of \cite{EG} used order convergence rather than the norm topology, and we find the definition in \cite{EG} more practical for the purpose of this paper. We assume that $\mathcal{E}$ is a Dedekind complete Riesz space throughout the section unless otherwise stated.

Let $(M,\rho)$ be a metric space. We denote by $B(z,r)=\{w\in M:\rho(z,w)<r\}$ the open ball centered at $z\in M$ with radius $r>0$.
\begin{definition}
    A function $u:M\to\mathcal{E}$ is said to be \emph{locally order bounded above on} $M$ if for every $z\in M$ and every $r>0$, the range $u(B(z,r))$ has its supremum in $\mathcal{E}$. We define 
\begin{equation*}
    M_r (u,z)=\curlyvee_{a\in B(z,r)}u(a)
\end{equation*}
whenever the supremum exists in $\mathcal{E}$. Similarly, $u:M\to\mathcal{E}$ is said to be \emph{order bounded above on} $M$ if $u(M)$ has an upper bound in $\mathcal{E}$.
\end{definition}
One analogously defines \emph{locally order boundedness below} and \emph{order boundedness below} for a function $u:M\to\mathcal{E}$. For a locally order bounded function $u:M\to\mathcal{E}$, we define $m_r(u,z)=\curlywedge_{a\in B(z,r)}u(a)$.
 
We denote by $\curlyvee_M u=\curlyvee\{u(z):z\in M\}$ and $\curlywedge_Mu=\curlywedge\{u(z):z\in M\}$ whenever $u$ is order bounded above or below on $M$, respectively.
\begin{definition}\label{usc_fun_defn}
    For a locally order bounded above function $u:M\to\mathcal{E}$, we define its \emph{order upper semicontinuous regularization} at a point $z\in M$ by 
\begin{equation*}
    \overline{u}(z)=\curlywedge_{r>0}M_r (u,z).
\end{equation*}
For a locally order bounded below function $u:M\to\mathcal{E}$, we define its \emph{order lower semicontinuous regularization} at a point $z\in M$ by 
\begin{equation*}
    \underline{u}(z)=\curlyvee_{r>0}m_r (u,z).
\end{equation*}
\end{definition}

Since $u(z)\preceq M_r (u,z)$, $\overline{u}(z)$ exists in $\mathcal{E}$. One immediately sees that $M_r (u,z)\downarrow \overline{u}(z)$ as $r\to 0^+$ and $u(z)\preceq \overline{u}(z)$. If $\overline{u}(z)=u(z)$, we say that $u$ is \emph{order upper semicontinuous at} $z$. Furthermore, if $u$ is order upper semicontinuous at every point of $M$, we say that $u$ is \emph{order upper semicontinuous on} $M$. 

As one might expect, a function $u:M\to\mathcal{E}$ is said to be \emph{order lower semicontinuous at} $z$ if $-u$ is order upper semicontinuous at $z$. We denote by $ousc(M,\mathcal{E})$ the class of $\mathcal{E}$-valued order upper semicontinuous functions defined on $M$. One immediately observes that a function $u\in ousc(M,\mathcal{E})$ is order bounded above if the metric space $M$ is totally bounded.

\begin{remark}\label{rem:ousc_reg}
    $\overline{u}\in ousc(M,\mathcal{E})$ when $u:M\to\mathcal{E}$ is a a locally order bounded above function. Indeed, let $u:M\to\mathcal{E}$ be a locally order bounded function. For every $z\in M$ and $r>0$, it is clear that $\overline{u}(z)\preceq M_r(u,z)\preceq M_r(\overline{u},z)$. If $a\in B(z,r)$, then $B(a,r)\subset B(z,2r)$ and so $\overline{u}(a)\preceq M_r(u,a)\preceq M_{2r}(u,z)$ holds for every $a\in B(z,r)$. Hence, $M_r(\overline{u},z)\preceq M_{2r}(u,z)$. As $r\downarrow0$, $M_{2r}(u,z)\downarrow\overline{u}(z)$ and $M_r(\overline{u},z)\downarrow\overline{(\overline{u})}(z)$. We deduce that $\overline{(\overline{u})}(z)=\overline{u}(z)$. Thus, $\overline{u}$ belongs to $ousc(M,\mathcal{E})$.
\end{remark}

If $u:M\to\mathcal{E}$ is a function that is both order upper and lower semicontinuous at a point $z\in M$, we say that $u$ is \emph{order continuous at} $z$. We will denote by $o$-$C(M,\mathcal{E})$ the space of order continuous functions from $M$ to $\mathcal{E}$. If $u:M\to\mathcal{E}$ is order continuous on a totally metric space $M$, then $u$ is order bounded on $M$.

A nonempty subset $\mathcal{C}$ of functions from $M$ to $\mathcal{E}$ is called a \emph{cone} if the following conditions hold:
\begin{compactenum}[\itshape (i)]
    \item $x+y$ is in $\mathcal{C}$ whenever $x,y\in\mathcal{C}$,
    \item $\alpha x$ is in $\mathcal{C}$ whenever $x\in\mathcal{C}$ and $\alpha\in[0,\infty)$.
\end{compactenum}

\begin{lemma}\label{lim_dec}
Let $M$ be a metric space and $\mathcal{E}$ a Dedekind complete Riesz space. 
\begin{compactenum}[\itshape (i)]
    \item $ousc(M,\mathcal{E})$ is a cone of functions.
    \item Let $\{u_i\}_{i\in\mathcal{I}}$ be a net in $ousc(M,\mathcal{E})$ with $u_i(z)\downarrow u(z)$ for every $z\in M$. Then $u\in ousc(M,\mathcal{E})$.
    \item For any $u,v\in ousc(M,\mathcal{E})$, the functions $u\curlyvee v$ and $u\curlywedge v$ belong to $ousc(M,\mathcal{E})$.  
\end{compactenum}        
\end{lemma}

\begin{proof}
\begin{compactenum}[\itshape (i)]
    \item The proof follows from the definition of a cone of functions.
    \item For every $z\in M$ and $r>0$, $u_i$ is order bounded above on $B(z,r)$ for each index $i$ and so is $u$. Then, $\overline{u}(z)$ exists in $\mathcal{E}$ and $\overline{u}(z)\preceq \overline{u_i}(z)=u_{i}(z)$ for every $i$. Taking the order limit over $i$, this implies that $\overline{u}(z)\preceq u(z)$. Therefore, the function $u$ is order upper semicontinuous on $M$.
    \item Let $u,v\in ousc(M,\mathcal{E})$. For given $z\in M$ and $r>0$, $M_r(u,z)$ and $M_r(v,z)$ exist in $\mathcal{E}$. Hence, $u\curlyvee v$ is order bounded above by $M_r(u,z)\curlyvee M_r(v,z)$ on $B(z,r)$, so $\overline{(u\curlyvee v)}(z)$ exists and satisfies $\overline{(u\curlyvee v)}(z)\preceq M_r(u,z)\curlyvee M_r(v,z)$. By letting $r\to 0^+$ in this inequality, we deduce that $\overline{(u\curlyvee v)}(z)\preceq u(z)\curlyvee v(z)$ and thus $u\curlyvee v$ is order upper semicontinuous at $z$. Similarly, one shows that $u\curlywedge v\in ousc(M,\mathcal{E})$.
\end{compactenum}
\end{proof}

\section{Order Integration}\label{Sec: Integration}

We recall some basic notions of integration for functions taking values in a Banach space. In this section we also define the so-called \emph{order integral}, for functions taking values in a Banach lattice. Let $\mathcal{E}$ be a Banach space, $(M,\rho)$ a metric space and $(M,\Sigma,\mu)$ a finite complete scalar measure space. The standard notions of \textit{regularity of $\mu$, simple functions, $\mu$-measurability, Bochner integrability of functions} are utilized. We denote the Bochner integral over a set $A\in\Sigma$ with respect to $\mu$ by $\int_A u\,d\mu$. For a comprehensive treatment of measures and integration of Banach space-valued functions, we refer the reader to \cite{DU}.

\emph{Let $M$ be a metric space and $(M,\Sigma,\mu)$ a complete finite positive Borel measure space. Unless otherwise is stated, we assume that $\mathcal{E}$ is a Dedekind complete Banach lattice whose positive order continuous functionals separate points for the rest of the paper. We define order integrals for $\mathcal{E}$-valued functions as follows.}

Let $u:M\to\mathcal{E}$ be an order bounded function. Let $S_u$ be the set of all $\mathcal{E}$-valued Borel simple functions $s:M\to \mathcal{E}$ such that $s(t)\succeq u(t)$ for every $t\in M$. For simple functions, the definition of the integral is unambiguous. If $s(t)=\sum_{k=1}^m\chi_{A_k}(t)x_k$, then we define the order integral of $s$ over $M$ as $\int_M s\,d\mu=\sum_{k=1}^m\mu (A_k)x_k$. We define the \emph{upper order integral} of $u$ by
\begin{align*}
    \int^{\overline{o}}_M u\,d\mu=\curlywedge\left \{\int_M s\,d\mu:s\in S_u\right \}.
\end{align*}
The infimum exists and it is unique in $\mathcal{E}$ since the set $\left \{\int_M s\,d\mu:s\in S_u\right \}$ is lower bounded in $\mathcal{E}$ and $\mathcal{E}$ is Dedekind complete. The upper order integral is in general sublinear; it need not be additive.

We define $\mathcal{C}$ to be the cone of all functions $u:M\to\mathcal{E}^+$ such that there exists a sequence $s_n:M\to\mathcal{E}$ of Borel simple functions with $s_n(t)\downarrow u(t)$ pointwise in $\mathcal{E}$. The space $\mathcal{V}=\mathcal{C}-\mathcal{C}$ is linear.

\begin{proposition}\label{Prop:ApprxmSimple}
Let $M$ be a metric space and let $(M,\Sigma,\mu)$ be a finite positive measure space. Let $\mathcal{E}$ be a Dedekind complete Banach lattice whose positive order continuous functionals separate points. If $u\in\mathcal{C}$, $s_n:M\to\mathcal{E}$ is a sequence of Borel simple functions and $s_n(t)\downarrow u(t)$ pointwise in $\mathcal{E}$ for every $t\in M$, then 
\begin{align*}
    \int^{\overline{o}}_M u\,d\mu=\curlywedge_n\int_M s_n\,d\mu.
\end{align*}
\end{proposition}

\begin{proof}
    It is clear that $\curlywedge_n\int_M s_n\,d\mu\succeq \int^{\overline{o}}_M u\,d\mu$. Let $S$ be the Riesz space of Borel simple functions from $M$ to $\mathcal{E}$. For $s(t)=\sum_{k=1}^m\chi_{A_k}(t)y_k\in S$, let $I(s)=\sum_{k=1}^m\mu (A_k)y_k$. Then $I$ is a positive linear operator from $S$ to $\mathcal{E}$. 
    
    First, we show that $I$ is $\sigma$-order continuous on $S$. Suppose we have $r_n\in S$ such that $r_n\downarrow 0$ pointwise in the order of $\mathcal{E}$. We prove that $I(r_n)\downarrow 0$ in $\mathcal{E}$. For each $n$, $I(r_n)\succeq I(r_{n+1})\succeq0$ holds, and since $\mathcal{E}$ is Dedekind complete, $w=\curlywedge_nI(r_n)$ exists in $\mathcal{E}$. Let $x'\in\mathcal{E}'_{n,+}$ be arbitrary. Then $x'(r_n(t))\downarrow 0$ in $\mathbb{R}$ for every $t\in M$. Note also that the function $t\mapsto x'(r_1(t))$ is a bounded scalar simple function and so $\mu$-integrable. Since $0\leq x'(r_n(t))\leq x'(r_1(t))$ for every $t\in M$, each $x'(r_n(t))$ is a scalar simple $\mu$-integrable function. By the scalar Monotone Convergence Theorem, we have
    \begin{equation*}
        0\leq x'(w)\leq x'(I(r_n))=\int_Mx'(r_n(t))d\mu(t)\downarrow 0,
    \end{equation*}
    as $n\to\infty$. This implies $x'(w)=0$ for $x'\in\mathcal{E}'_{n,+}$. Since positive order continuous functionals separate points of $\mathcal{E}$, $w$ must be equal to $0$ which implies that $I(r_n)\downarrow0$ in $\mathcal{E}$.

    Let $r\in S_u$ be an arbitrary simple function. Suppose that $s_n\in S_u$ and $s_n\downarrow u$ pointwise on $M$. Define $v_n=(s_n-r)^+$. So $v_n$ is simple and $v_n(t)\downarrow 0$ for each $t\in M$ as $\curlywedge _n(s_n(t)-r(t))=u(t)-r(t)\preceq 0$. Hence, $I(v_n)\downarrow 0$ in $\mathcal{E}$. Notice that $s_n(t)\preceq r(t)+v_n(t)$ for every $t\in M$. Because $I$ is a positive linear operator on simple functions, $I(s_n)\preceq I(r)+I(v_n)$. Taking the infimum over $n$ on both sides gives $\curlywedge_n I(s_n)\preceq I(r)$. This implies $\curlywedge_n I(s_n)\preceq \curlywedge_{r\in S_u}I(r)$. Therefore, $\curlywedge_n I(s_n)= \curlywedge_{r\in S_u}I(r)$ which establishes the desired equality. 
\end{proof}

As a consequence of Proposition \ref{Prop:ApprxmSimple}, the order integral of a function in $\mathcal{C}$ is independent of the choice of the approximating sequence of simple functions and it behaves well on the cone $\mathcal{C}$. It is also clear from Proposition \ref{Prop:ApprxmSimple} that the upper order integral distributes over finite sums of functions from $\mathcal{C}$. Indeed, if $u,v\in\mathcal{C}$, let $s_n$ and $r_n$ be Borel simple functions as in Proposition \ref{Prop:ApprxmSimple} such that $s_n$ and $r_n$ decrease pointwise in order to $u$ and $v$ on $M$, respectively. Then $s_n+r_n$ decreases pointwise in order to $u+v$ on $M$. Since 
\begin{align*}
    \int_M(s_n+r_n)\,d\mu=\int_M s_n\,d\mu+\int_M r_n\,d\mu,
\end{align*}
the left-hand side decreases to $\int^{\overline{o}}_M(u+v)\,d\mu$, while the right-hand side decreases to $\int^{\overline{o}}_M u\,d\mu+\int^{\overline{o}}_M v\,d\mu$. It is trivial to see that $\int^{\overline{o}}_M(\alpha u)\,d\mu=\alpha\left (\int^{\overline{o}}_M u\,d\mu\right )$ for functions in $\mathcal{C}$ when $\alpha\geq 0$. From now on we denote the upper order integral of a function $u\in\mathcal{C}$ by $\int^{o}_M u\,d\mu$.
We extend the definition of the order integral to $\mathcal{V}$ in the obvious way as follows: Let $w=u-v\in\mathcal{V}$, $u,v\in\mathcal{C}$. Define the \emph{order integral} of $w$ by
\begin{align*}
\int^{o}_M w\,d\mu=\int^{o}_M u\,d\mu-\int^{o}_M v\,d\mu.
\end{align*}
We note that the order integral of a function $w$ in $\mathcal{V}$ is independent of its decomposition in terms of functions in $\mathcal{C}$ and order integration on $\mathcal{V}$ is linear. If $u,v\in\mathcal{V}$ satisfy $u\preceq v$ on $M$, $v-u=w_1-w_2$ where $w_1,w_2\in\mathcal{C}$. Then $w_2\preceq w_1$ on $M$, hence $S_{w_1}\subset S_{w_2}$. This implies $\int_M^o w_2\,d\mu\preceq \int_M^ow_1\,d\mu$. By the linearity of the integral on $\mathcal{V}$, we conclude that $\int^o_Mu\,d\mu\preceq\int^o_Mv\,d\mu$. Thus the order integral is monotone on $\mathcal{V}$.

The following proposition demonstrates that order upper semicontinuous functions on a totally bounded metric space are order limits of decreasing Borel simple functions.

\begin{proposition}\cite[Proposition 3.1]{EG}\label{Prop:semi_cont_as_lim_simple_fun}
Let $(M,\rho)$ be a totally bounded metric space, $\mathcal{E}$ a Dedekind complete Riesz space and $u\in ousc(M,\mathcal{E})$. Then there exists a sequence of Borel simple functions $b_n:M\to\mathcal{E}$ such that $b_n(z)\downarrow u(z)$ in order for every $z\in M$. 
\end{proposition}
Hence, order bounded functions in $ousc(M,\mathcal{E})$ belong to $\mathcal{V}$ if $M$ is totally bounded.

\section{Plurisubharmonic Functions}\label{Sec:PSH FUNCS}

In this section, we will introduce plurisubharmonic functions taking values in a Banach lattice. Recall that a function $u:\Omega\to [-\infty,\infty)$ is said to be plurisubharmonic on an open subset $\Omega\subset\mathbb{C}^n$ if $u$ is upper semicontinuous and $u$ satisfies the submean value inequality, that is,
\begin{equation*}
u(z_{0})\leq \int_0^{2\pi} u(z_{0}+e^{it}\omega)\frac{dt}{2\pi}
\end{equation*}
for every $z_{0}\in\Omega$ and $\omega\in\mathbb{C}^{n}$ such that $\{z_{0}+\lambda\omega:\lambda\in\mathbb{C}, |\lambda|\leq 1\}\subset\Omega$. We denote the set of all (scalar) plurisubharmonic functions on $\Omega$ by $psh(\Omega)$.

\begin{definition}\label{defn_usc_psh}
Let $\Omega$ be an open subset of $\mathbb{C}^n$, and let $\mathcal{E}$ be a Dedekind complete Banach lattice.
A function $u:\Omega\to \mathcal{E}$ is said to be \emph{plurisubharmonic on} $\Omega$ if  
    \begin{compactenum}[\itshape (i)]
        \item $u$ is order bounded. 
        \item $u$ is in $ousc(\Omega,\mathcal{E})$.
        \item The submean value inequality holds, that is,
            \begin{equation*}
				u(z_{0})\preceq \int_{[0,2\pi]}^{o}u(z_{0}+e^{it}\omega)\frac{dt}{2\pi}
			\end{equation*}
        for every $z_{0}\in\Omega$ and $\omega\in\mathbb{C}^{n}$ such that $\{z_{0}+\lambda\omega:\lambda\in\mathbb{C}, |\lambda|\leq 1\}\subset\Omega$.
   \end{compactenum} 
We denote by $psh(\Omega,\mathcal{E})$ the set of $\mathcal{E}$-valued plurisubharmonic functions on $\Omega$.
\end{definition}

It is well-known that the supremum of an upper bounded family of plurisubharmonic scalar functions becomes plurisubharmonic again after regularization. Next we prove an analogous result for functions taking values in a Banach lattice.

\begin{definition}\label{usc_reg_cl_Omega}
    Let $\Omega$ be a nonempty open subset of $\mathbb{C}^n$ and $u:\Omega\to\mathcal{E}$ an order bounded function. We define $u^*$, the upper semicontinuous regularization of $u$ on $\overline{\Omega}$, by setting
    \begin{equation*}
        u^*(z)=\begin{cases}
            \overline{u}(z)&,z\in\Omega,\\
            \curlywedge_{r>0}\curlyvee_{w\in B(z,r)\cap \Omega}u(w)&,z\in\partial\Omega.
        \end{cases}
    \end{equation*}
   For the function $u:\Omega\to\mathcal{E}$, we define $u_*$, the lower semicontinuous regularization of $u$ on $\overline{\Omega}$, similarly by setting 
    \begin{equation*}
        u_*(z)=\begin{cases}
            \underline{u}(z)&,z\in\Omega,\\
            \curlyvee_{r>0}\curlywedge_{w\in B(z,r)\cap \Omega}u(w)&,z\in\partial\Omega.
        \end{cases}
    \end{equation*}
\end{definition}

\begin{remark}\label{usc_reg_ousc}
$u^*$ belongs to $ousc(\overline{\Omega},\mathcal{E})$ when $u$ is order bounded on $\Omega$. Indeed, let $u:\Omega\to\mathcal{E}$ be an order bounded function. Since $\curlywedge_{\Omega} u \preceq u^*(w) \preceq \curlyvee_{\Omega} u$ for every $w \in \overline{\Omega}$, the function $u^*$ is order bounded on $\overline{\Omega}$. For every $a\in\overline{\Omega}$, $M_r(u^*, a) := \curlyvee_{\zeta \in B(a,r) \cap \overline{\Omega}} u^*(\zeta)$ and $\overline{u^*}(a) = \curlywedge_{r>0} M_r(u^*, a)$ exist in $\mathcal{E}$.

If $z\in\Omega$, choose $r_0>0$ such that $B(z,r)\subset\Omega$ for every $r\in(0,r_0/2)$. Then 
\begin{equation*}
    u^*(z)=\overline{u}(z)\preceq\curlyvee_{w\in B(z,r)\cap\Omega}u(w)\preceq\curlyvee_{w\in B(z,2r)\cap\Omega}u(w)
\end{equation*}
holds for every $r\in(0,r_0/2)$ (see Remark \ref{rem:ousc_reg}). As $\curlyvee_{w\in B(z,2r)\cap\Omega}u(w)\downarrow \overline{u}(z)=u^*(z)$, letting $r\downarrow 0$ in the last inequality yields that $u^*$ is order upper semicontinuous at $z\in\Omega$.

If $z\in\partial\Omega$, for $r>0$, we have
\begin{equation}\label{eqn_rem_usc_reg}
    u^*(z)\preceq\curlyvee_{w\in B(z,r)\cap\Omega}u(w)\preceq\curlyvee_{w\in B(z,r)\cap\overline{\Omega}}u(^*w)\preceq\curlyvee_{w\in B(z,2r)\cap\Omega}u(w).
\end{equation}
Let $0<r'<r$ and $a\in B(z,r')\cap\overline{\Omega}$. Then $u^*(a)\preceq\curlywedge_{w\in B(a,r')\cap\Omega}u(w)\preceq \curlywedge_{w\in B(z,2r)\cap\Omega}u(w)$ holds, since $B(a,r')\cap\Omega\subset B(z,2r)\cap\Omega$. By letting $r\downarrow0$ in (\ref{eqn_rem_usc_reg}), we conclude that $\overline{u^*}(z)\preceq u^*(z)$.
This shows that for given order bounded function $u : \Omega \to \mathcal{E}$, its upper semicontinuous regularization $u^*$ on $\overline{\Omega}$ belongs to $ousc(\overline{\Omega}, \mathcal{E})$.
\end{remark}

\begin{proposition}\label{prop_sup_psh}
    Let $\Omega$ be a domain in $\mathbb{C}^n$ and let $\{u_{\alpha}\}_{\alpha\in I}$ be a family of functions in $psh(\Omega,\mathcal{E})$. Suppose that the upper envelope $u$, $u(z)=\curlyvee_{\alpha}u_{\alpha}(z)$ for $z\in\Omega$, is order bounded above on $\Omega$. Then $u^*\in psh(\Omega,\mathcal{E})$.
\end{proposition}

\begin{proof}
The upper envelope $u$ is order bounded on ${\Omega}$. Indeed, let $\alpha_0\in I$ and observe that $u\succeq u_{\alpha_0}\succeq \curlywedge_{\Omega}u_{\alpha_0}=:x$. Replacing $u$ by $u-x$ if necessary, we may assume that $u\succeq 0$. Hence, $u$ and $u^*$ are positive and order bounded above on $\Omega$. As we observed in Remark \ref{usc_reg_ousc}, $u^*$ is order upper semicontinuous on $\Omega$.

We now continue with showing that $u^*$ is plurisubharmonic on $\Omega$. Let $z\in \Omega$ and $\omega\in\mathbb{C}^n$ such that $L(z,\omega):=\{z+\lambda \omega:\lambda\in \mathbb{C}, \,\,|\lambda|\leq 1 \}\subset \Omega$. Since $\Omega$ is open, there exists $r_0>0$ such that $\overline{B}(z,r_0)\subset \Omega$ and for every $a\in \overline{B}(z,r_0)$, $L(a,\omega)\subset \Omega$. Define the function $\Phi:\overline{B}(z,r_0)\times\overline{\mathbb{D}}\to\mathbb{C}^n$ given by $(a,\lambda)\mapsto a+\lambda \omega$. Notice that as $L(a,\omega)=\{a+\lambda\omega:\lambda\in\overline{\mathbb{D}}\}\subset\Omega$ for every $a\in\overline{B}(z,r_0)$, the range of $\Phi$, $U=\cup_{a\in \overline{B}(z,r_0)}L(a,\omega)$, is a subset of $\Omega$. Moreover, $\Phi$ is a continuous function on $\overline{B}(z,r_0)\times\overline{\mathbb{D}}$. Therefore $U$ is a compact subset of $\Omega$. Set $\tau=\curlyvee_U u^*$. By \cite[Proposition 2.3]{EG}, the functions $\varphi_k\in\text{o-}C(U,\mathcal{E})\cap C(U,\mathcal{E})$, given by $\varphi_k(\zeta)=\curlyvee_{\eta\in U}[u^*(\eta)-k\vert\zeta-\eta\vert\,]\tau$, $\zeta\in U, k\in\mathbb{N}$, satisfy $\varphi_k\downarrow u^*$ pointwise on $U$ and also satisfy the estimate 
\begin{equation}\label{order-Lip-estimate}
    \vert\varphi_k(\zeta)-\varphi_k(\zeta')\vert\preceq k\vert \zeta-\zeta'\vert\tau
\end{equation}
for every $\zeta,\zeta'\in U$. Let $r'\in(0,r_0)$ and $a\in B(z,r')$. For every $t\in[0,2\pi]$ and $\alpha\in I$, we have 
\begin{equation*}
    u_\alpha(a+e^{it}\omega)\preceq u^*(a+e^{it}\omega)\preceq\varphi_k(a+e^{it}\omega)\preceq\varphi_k(z+e^{it}\omega)+kr'\tau.
\end{equation*}
By the linearity and monotonicity of the order integral on $\mathcal{V}$, we observe for every $\alpha\in I$ and $a\in B(z,r')$ that 
\begin{equation*}
    \begin{split}
        u_\alpha(a)&\preceq\int^o_{[0,2\pi]}u_\alpha(a+e^{it}\omega)\frac{dt}{2\pi}
        \preceq\int^o_{[0,2\pi]}\varphi_k(a+e^{it}\omega)\frac{dt}{2\pi}\\&\preceq\int^o_{[0,2\pi]}\varphi_k(z+e^{it}\omega)\frac{dt}{2\pi}+kr'\tau,
    \end{split}
\end{equation*}
and by taking the supremum over $\alpha$, we have 
\begin{equation*}
    u(a)\preceq\int^o_{[0,2\pi]}\varphi_k(z+e^{it}\omega)\frac{dt}{2\pi}+kr'\tau.
\end{equation*}
Now by taking the supremum over $a\in B(z,r')$,
\begin{equation*}
    M_{r'}(u,z)\preceq\int^o_{[0,2\pi]}\varphi_k(z+e^{it}\omega)\frac{dt}{2\pi}+kr'\tau.
\end{equation*}
Letting $r'\downarrow0$, we obtain 
\begin{equation*}
    u^*(z)\preceq\int^o_{[0,2\pi]}\varphi_k(z+e^{it}\omega)\frac{dt}{2\pi}
\end{equation*}
for every $k\in\mathbb{N}$.

For each $k\in\mathbb{N}$, choose an integer $m_k\geq 2\pi k^2\vert\omega\vert+1$. Take the partition of the interval $[0,2\pi]$ into $m_k$ pairwise disjoint subintervals $I_{j,k}, 1\leq j\leq m_k,$ of length $2\pi/m_k$ given by 
\begin{equation*}
    I_{j,k} = \left[\frac{2\pi(j-1)}{m_k},\, \frac{2\pi j}{m_k}\right) \quad (1 \le j \le m_k - 1),
    \qquad
    I_{m_k,k} = \left[\frac{2\pi(m_k-1)}{m_k},\, 2\pi\right].
\end{equation*}
Let us define the Borel simple function
\begin{equation*}
    s_k(t)=\sum_{j=1}^{m_k}\chi_{I_{j,k}}(t)\left(\varphi_k(z+e^{it_{j,k}}\omega)+\frac{1}{k}\tau\right),\quad t\in[0,2\pi].
\end{equation*}
For $t\in I_{j,k}$, by using the estimate (\ref{order-Lip-estimate}) for $\varphi_k$, we have
\begin{equation*}
\begin{split}
    \vert\varphi_k(z+e^{it}\omega)-\varphi_k(z+e^{it_{j,k}}\omega)\vert&\preceq k\vert\omega\vert\vert e^{it}-e^{it_{j,k}}\vert\tau\preceq k\vert\omega\vert\left\vert\int^t_{t_{j,k}}ie^{is}\,ds\right\vert\tau\\&\preceq k\vert\omega\vert\vert t-t_{j,k}\vert\tau\preceq \frac{2\pi k\vert\omega\vert}{m_k}\tau \preceq\frac{1}{k}\tau.
\end{split}
\end{equation*}
So, $\varphi_k(z+e^{it}\omega)\preceq s_k(t)\preceq\varphi_k(z+e^{it}\omega)+\frac{2}{k}\tau$ holds for every $t\in[0,2\pi]$. For $m\in\mathbb{N}$, we define the Borel simple function $b_m(t)=\curlywedge_{k=1}^ms_k(t), t\in[0,2\pi]$. Since $\{\varphi_k\}$ is a decreasing sequence of functions, we have
\begin{equation*}
        u^*(z+e^{it}\omega)\preceq\varphi_m(z+e^{it}\omega)\preceq b_m(t)\preceq s_m(t)\preceq\varphi_m(z+e^{it}\omega)+\frac{2}{m}\tau
\end{equation*}
for all $t\in[0,2\pi]$. Thus $b_m(t)\downarrow u^*(z+e^{it}\omega)$ pointwise in $\mathcal{E}$, and 
\begin{equation*}
    u^*(z)\preceq\int^o_{[0,2\pi]}\varphi_m(z+e^{it}\omega)\frac{dt}{2\pi}\preceq\int^o_{[0,2\pi]}b_m(t)\frac{dt}{2\pi}
\end{equation*}
By Proposition \ref{Prop:ApprxmSimple}, we conclude that 
\begin{equation*}
    u^*(z)\preceq\int^o_{[0,2\pi]}u^*(z+e^{it}\omega)\frac{dt}{2\pi}.
\end{equation*}
Hence, $u^*\in psh(\Omega,\mathcal{E})$.
\end{proof}

If $\varphi$ is an $\mathcal{E}$-valued function on $\overline{\Omega}$, and if $\mathcal{F}$ is a cone of functions from $\overline{\Omega}$ to $\mathcal{E}$, let
\begin{eqnarray*}
    \mathcal{F}(\varphi)=\{u\in\mathcal{F}:u\preceq\varphi \text{ on } \overline{\Omega}\}.
\end{eqnarray*}
For any $z\in\overline{\Omega}$, we define the upper envelope
\begin{eqnarray*}
 S^\mathcal{F}\varphi(z)=\curlyvee\{u(z):u\in\mathcal{F}(\varphi)\}
\end{eqnarray*}
whenever the supremum exists in $\mathcal{E}$. 
Specifically, we consider the cone $\mathcal{F}=psh(\Omega,\mathcal{E})\cap ousc(\overline{\Omega},\mathcal{E})$ when $\Omega$ is a bounded open subset of $\mathbb{C}^n$. The theorem below suggests a method for generating new plurisubharmonic functions via a given function. 

\begin{theorem}\label{upper_env_psh}
Let $\Omega$ be a bounded domain in $\mathbb{C}^n$, and let $\mathcal{E}$ be a Dedekind complete Banach lattice. If $\varphi\in ousc(\overline{\Omega},\mathcal{E})$ is order bounded, the upper envelope $S^{{\mathcal{F}}}\varphi$ is plurisubharmonic and belongs to ${\mathcal{F}}(\varphi)$.
\end{theorem}
\begin{proof}
Obviously, the constant function $\curlywedge_{\overline{\Omega}}\varphi$ belongs to $\mathcal{F}(\varphi)$, so the upper envelope $S^\mathcal{F}\varphi$ is a well-defined function satisfying 
\begin{equation*}
    \curlywedge_{\overline{\Omega}}\varphi\preceq S^\mathcal{F}\varphi(z)\preceq\overline{S^\mathcal{F}\varphi}(z)\preceq\curlyvee_{\overline{\Omega}}\varphi
\end{equation*}
for every $z\in\overline{\Omega}$. Clearly, $\overline{S^\mathcal{F}\varphi}$ belongs to $ousc(\overline{\Omega},\mathcal{E})$. Recall that $(S^\mathcal{F}\varphi)^*= \overline{S^\mathcal{F}\varphi}$ on $\Omega$. Hence, by Proposition \ref{prop_sup_psh}, $\overline{S^\mathcal{F}\varphi}\in psh(\Omega,\mathcal{E})\cap ousc(\overline{\Omega},\mathcal{E})$. Since $\overline{S^\mathcal{F}\varphi}\preceq\varphi$ on $\overline{\Omega}$, $\overline{S^\mathcal{F}\varphi}$ belongs to $\mathcal{F}(\varphi)$. So $\overline{S^\mathcal{F}\varphi}= S^\mathcal{F}\varphi\in\mathcal{F}(\varphi)$ on $\overline{\Omega}$.
\end{proof}

\begin{remark}\label{Rem:OrderContFunct}
Let $(M,\rho)$ be a compact metric space, $\Sigma$ the Borel $\sigma$-algebra of $M$, $(M,\Sigma,\mu)$ a complete finite positive Borel measure space and $u\in ousc(M,\mathcal{E})$ order bounded. 
If positive order continuous functionals separate points of $\mathcal{E}$, then:
\begin{compactenum}[\itshape (i)]
\item In Proposition \ref{Prop:semi_cont_as_lim_simple_fun}, the simple functions satisfy $x'(b_n(z))\downarrow x'(u(z))$ for every $x'\in\mathcal{E}'_{n,+}$ and every $z\in M$.
\item For every $x'\in\mathcal{E}'_{n,+}$, the function $x'\circ u$ is a Borel measurable, $\mu$-integrable function such that 
\begin{equation*}
    x'\left(\int^o_M u\,d\mu\right)=\int_M(x'\circ u)\,d\mu.
\end{equation*}
\end{compactenum}
\end{remark}

It is a well-known result that plurisubharmonicity for scalar valued functions is a local property, that is, a function $u:\Omega\to[-\infty,\infty)$ is plurisubharmonic on $\Omega$ if and only if for every $z\in\Omega$, $u$ is plurisubharmonic on some neighborhood of $z$.

\begin{proposition}\label{Prop:MaxPri}
Let $\Omega$ be a domain in $\mathbb{C}^n$, $\mathcal{E}$ a Dedekind complete Banach lattice whose positive order continuous functionals separate points. 
\begin{compactenum}[\itshape (i)]
    \item If $u\in ousc(\Omega,\mathcal{E})$, then $x'\circ u$ is upper semicontinuous on $\Omega$ for every $x'\in\mathcal{E}'_{n,+}$. 
    \item An order bounded function $u\in ousc(\Omega,\mathcal{E})$ belongs to $psh(\Omega,\mathcal{E})$ if and only if $x'\circ u\in psh(\Omega)$ for every $x'\in\mathcal{E}'_{n,+}$. As a consequence, $u$ is plurisubharmonic on $\Omega$ if and only if it is locally plurisubharmonic on $\Omega$. Moreover, if $u\in psh(\Omega,\mathcal{E})\cap ousc(\overline{\Omega},\mathcal{E})$, then $x'\circ u\in psh(\Omega)\cap usc(\overline{\Omega})$.
    \item (Maximum Principle) If $\Omega$ is bounded, $u\in psh(\Omega,\mathcal{E})\cap ousc(\overline{\Omega},\mathcal{E})$, and $\tau\in\mathcal{E} $ with $u\preceq \tau$ on $\partial\Omega$, then $u\preceq \tau$ on $\overline{\Omega}$.
\end{compactenum}
\end{proposition}

\begin{proof}
\begin{compactenum}[\itshape (i)]
    \item Let $z\in\Omega$ and $x'\in\mathcal{E}'_{n,+}$. For $r>0$, we have $M_r(x'\circ u,z)\leq x'(M_r(u,z))$. Since $M_r(u,z)\downarrow u(z)$ as $r\downarrow0$ and $x'$ is order continuous, by taking the infimum over $r>0$ in the last inequality, we have 
    \begin{equation*}
        x'(u(z))\leq \overline{x'\circ u}(z)\leq \inf_{r>0}x'\left(M_r(u,z)\right)=x'(u(z)),
    \end{equation*}
    hence $x'\circ u$ is upper semicontinuous on $\Omega$.
    \item Let $z_0\in\Omega$ and $\omega\in\mathbb{C}^n$ be given such that $L(z_0,\omega)=\{z_0+\lambda\omega:\lambda\in\mathbb{C}, \vert\lambda\vert\leq 1\}\subset\Omega$. Without loss of generality, we assume that $u\succeq 0$ on $\Omega$. By Proposition \ref{Prop:semi_cont_as_lim_simple_fun}, there exists a sequence of Borel simple functions $\{b_k\}$ on $[0,2\pi]$ such that $b_k(t)\downarrow u(z_0+e^{it}\omega)$ pointwise for every $t\in [0,2\pi]$. Proposition \ref{Prop:ApprxmSimple} yields that 
    \begin{equation*}
        \int_{[0,2\pi]}b_k(t)\frac{dt}{2\pi}\downarrow\int^o_{[0,2\pi]}u(z_0+e^{it}\omega)\frac{dt}{2\pi}
    \end{equation*}
    in $\mathcal{E}$. For any $x'\in\mathcal{E}'_{n,+}$,
    \begin{equation}\label{Prop_psh_eqn_1}
    \begin{split}
            x'\left(\int^o_{[0,2\pi]}u(z_0+e^{it}\omega)\frac{dt}{2\pi}\right)&=\inf_k\int_0^{2\pi}x'(b_k(t))\frac{dt}{2\pi}\\
            &=\int_0^{2\pi}x'(u(z_0+e^{it}\omega))\frac{dt}{2\pi}
    \end{split}
    \end{equation}
    follows from the Monotone Convergence Theorem. Then, if $u\in psh(\Omega,\mathcal{E})$, equation (\ref{Prop_psh_eqn_1}) combined with part ($i$) implies that $x'\circ u\in psh(\Omega)$. Conversely, if $x'\circ u\in psh(\Omega)$ for every $x'\in\mathcal{E}'_{n,+}$, then equation (\ref{Prop_psh_eqn_1}) gives 
    \begin{equation*}
        x'(u(z_0))\leq x'\left(\int^o_{[0,2\pi]}u(z_0+e^{it}\omega)\frac{dt}{2\pi}\right).
    \end{equation*}
    Since positive order continuous functionals determine the order on $\mathcal{E}$, the function $u$ satisfies the submean value inequality and thus $u\in psh(\Omega,\mathcal{E})$.

    If $u$ is plurisubharmonic on $\Omega$, then it is obviously locally plurisubharmonic. Conversely, suppose that $u$ is locally plurisubharmonic on $\Omega$, that is, for given $z\in \Omega$, there exists some $s>0$ such that $B(z,s)\subset\Omega$ and $u$ is plurisubharmonic on $B(z,s)$. By the discussion above, $x'\circ u$ is plurisubharmonic on $B(z,s)$ for every $x'\in\mathcal{E}'_{n,+}$. Therefore, the scalar function $x'\circ u$ is plurisubharmonic on $\Omega$. It follows from the discussion above that $u$ is plurisubharmonic on $\Omega$.   
    
    The last assertion follows from part ($i$) on $\overline{\Omega}$.
    \item It follows from $(ii)$ that $x'(u(z))\leq x'(\tau)$ for every $z\in\partial\Omega$ and every $x'\in\mathcal{E}'_{n,+}$. The Maximum Principle for scalar plurisubharmonic functions gives that $x'(u(z))\leq x'(\tau)$ for every $z\in\overline{\Omega}$. Since positive order continuous functionals determine the order on $\mathcal{E}$, we conclude that $u(z)\preceq \tau$ on $\overline{\Omega}$.
\end{compactenum}
\end{proof}

\section{Perron-Bremermann Envelopes}\label{Sec:Env_by_bdry_data}

Let $\Omega$ be a bounded domain in $\mathbb{C}^{n}$. We denote by $\partial_S\Omega$ the Shilov boundary of $\Omega$. Recall that a point $p\in\partial\Omega$ is called a \emph{peak point} if there exists a function $u\in psh(\Omega)\cap C(\overline{\Omega})$ such that $u(p)=0$ and $u(\zeta)<0$ for every $\zeta\in \overline{\Omega}\setminus\{p\}$. The Shilov boundary of $\Omega$ is then defined as the closure of all peak points in the boundary. It is well-known that the Shilov boundary $\partial_S\Omega$ is the smallest closed subset of $\partial\Omega$ on which every function in $psh(\Omega)\cap C(\overline{\Omega})$ attains its maximum. The Shilov boundary relates deeply to the Dirichlet problem for the complex Monge-Ampère operator (see Subsection \ref{sec:motivation}). For a strictly pseudoconvex domain $\Omega$, the Shilov boundary coincides with the topological boundary. However, in general (for example if $\Omega$ is a polydisk), $\partial_S\Omega$ is a proper subset of $\partial\Omega$.

We will briefly explain the theory when all functions are scalar-valued because our adaptation looks slightly different from the usual approach but eventually gives the same conclusions. Recall that a domain $\Omega$ in $\mathbb{C}^n$ is said to be hyperconvex if it admits a bounded, continuous, negative plurisubharmonic exhaustion function. Let $\Omega$ be a hyperconvex bounded domain in $\mathbb{C}^n$, let $\varphi\in C(\partial\Omega)$, and consider the Perron-Bremermann envelope
\begin{equation*}
    u(z)=\sup \{v(z):v\in psh(\Omega)\cap usc(\overline{\Omega}),\ v\leq\varphi \text{ on } \partial\Omega\}
\end{equation*}
defined for $z\in\overline{\Omega}$. Let $v$ be a competitor for $\varphi$ in the upper envelope. Any hyperconvex domain is regular for the classical Dirichlet problem. Let $h_{\varphi}$ denote the harmonic solution to this problem for $\varphi$. By the Maximum Principle, $v(z)\leq h_{\varphi}(z)$ for every $z\in\overline{\Omega}$. Taking the supremum over all such $v$, $u(z)\leq h_{\varphi}(z)$ on $\overline{\Omega}$.
Thus, $u^*(\zeta)\leq\varphi(\zeta)$ for $\zeta\in\partial\Omega$. Since $u^*$ is plurisubharmonic on $\Omega$, $u^*=u$ on $\overline{\Omega}$.

Now let $p\in\partial\Omega$ be a peak point and let $\omega\in psh(\Omega)\cap C(\overline{\Omega})$ with $\omega(p)=0$ and $\omega(\zeta)<0$ for every $\zeta\in \overline{\Omega}\setminus\{p\}$. For any $\varepsilon>0$, there is a neighborhood $V\subset \partial\Omega$ such that $\varphi(\zeta)>\varphi (p)-\varepsilon$ on $V$. Define $v_{\varepsilon}(z)=\varphi(p)-\varepsilon+k\omega(z)$, where $k>0$ is chosen large enough such that $v_{\varepsilon}\leq \varphi$ on $\partial\Omega$. Since $v_{\varepsilon}$ is a competitor for $\varphi$, $u\geq v_{\varepsilon}$ on $\Omega$. Hence,
\begin{equation*}
 \liminf_{z\to p,\, z\in\Omega}u(z)\geq \varphi(p)-\varepsilon
\end{equation*}
for every $\varepsilon>0$. On the other hand, $\limsup_{z\to p,\,z\in\Omega}u(z)\leq \varphi(p)$. Therefore, $u^*(p)=\lim_{z\to p,\, z\in\Omega}u(z)=\varphi(p)$ for every peak point $p$. Since peak points are dense in the Shilov boundary, we obtain the same limit when $p\in\partial_S\Omega$. Moreover, it is routine to show that $u$ is maximal plurisubharmonic on $\Omega$, that is, $(dd^c u)^n=0$ in $\Omega$. Thus, if there is a solution to the Dirichlet problem for the HCMA operator (see Subsection \ref{sec:motivation}), then $u$ is the solution.

Recall that $\mathcal{F}=psh(\Omega,\mathcal{E})\cap ousc(\overline{\Omega},\mathcal{E})$. Let $\varphi:\partial\Omega\to\mathcal{E}$ be a function. We define 
\begin{equation*}
        \mathcal{U}(\varphi)=\{u\in \mathcal{F}:u\preceq\varphi \text{ on } \partial\Omega\}.
\end{equation*}
If $\mathcal{U}(\varphi)\neq\emptyset$, we define the Perron-Bremermann envelope $P\varphi$ of $\varphi$ by setting
\begin{equation*}
    P\varphi(z)=\curlyvee\left\{u(z):u\in\mathcal{U}(\varphi)\right\}
\end{equation*}
for $z\in\Omega$, whenever the supremum above exists in $\mathcal{E}$.

\begin{definition}
A function $u\in psh(\Omega,\mathcal{E})$ is said to be maximal if for every relatively compact open subset $G$ of $\Omega$ and for every $v\in psh({G},\mathcal{E})$ with $v^*\preceq u$ on $\partial G$, we have $v\preceq u$ in $G$. We denote by $mpsh(\Omega,\mathcal{E})$ the family of all maximal $\mathcal{E}$-valued plurisubharmonic functions on $\Omega$. 
\end{definition}

As we recalled before, we refer to \cite{AR} for further details on the harmonic solution $h_\varphi$ for given boundary data $\varphi:\partial\Omega\to\mathcal{E}$. We also denote by $h_\varphi$ the extension of the harmonic solution to $\overline{\Omega}$ with boundary values $\varphi$. 
 
We recall the neighborhood formulation of order continuity for functions on totally bounded metric spaces (see \cite[Proposition 2.1]{EG}): A function $f:M\to\mathcal{E}$ is order continuous at $p\in M$ if and only if there is a net $v_\alpha\downarrow0$ in $\mathcal{E}^+$ such that, for each $\alpha$, $\vert f(x)-f(p)\vert\preceq v_\alpha$ holds in some neighborhood of $p$. In particular, we recall that an order continuous function $f:M\to\mathcal{E}$ is locally order bounded. 

Arendt \cite{AR} proved that a function $u:\Omega\to\mathcal{E}$ taking values in a real Banach space $\mathcal{E}$ is harmonic if and only if it is weakly harmonic, that is, $x'\circ u:\Omega\to\mathbb{R}$ is harmonic for every $x'\in\mathcal{E}'$. As a consequence, a comparison principle for Banach lattice-valued harmonic functions is stated as follows:
  
Let $\Omega$ be a bounded open set in $\mathbb{R}^d$. If $u\in C(\overline{\Omega},\mathcal{E})$ is a harmonic function on $\Omega$ such that $0\preceq u$ on $\partial\Omega$, then $0\preceq u$ on $\overline{\Omega}$. 
  
\begin{proposition}\label{Thm:Harmonic}
    Let $\mathcal{E}$ be a Dedekind complete Banach lattice. Let $\Omega$ be a bounded domain in $\mathbb{C}^n$ that is regular for the classical Dirichlet problem. Let $\varphi\in o$-$C(\partial\Omega,\mathcal{E})\cap C(\partial\Omega,\mathcal{E})$. Then the harmonic solution $h_{\varphi}$ for $\varphi$ belongs to $o$-$C(\overline{\Omega},\mathcal{E})$.
\end{proposition}

\begin{proof}
Since $\varphi$ is order continuous on $\partial \Omega$, it is order bounded on $\partial\Omega$; that is, there exists some $\tau\in\mathcal{E}^+$ such that $\vert \varphi(x)\vert\preceq \tau$ for all $x\in\partial\Omega$. Consequently,
\begin{equation}\label{thm_harmonic_eqn_1}
    \vert h_\varphi(x)\vert\preceq \tau
\end{equation}
for all $x\in\overline{\Omega}$.

Let $\xi\in\partial\Omega$ be given. By the order continuity of $\varphi$ at $\xi$, there are a net $\{v_\alpha\}\subset\mathcal{E}^+$ with $v_\alpha\downarrow0$ and relative open neighborhoods $U_\alpha$ of $\xi$ in $\partial\Omega$ such that
\begin{equation}\label{thm_harmonic_eqn_2}
\vert\varphi(\zeta)-\varphi(\xi)\vert\preceq v_\alpha
\end{equation}
for all $\zeta\in U_\alpha$.
Choose a scalar continuous function $g_\alpha$ on $\partial\Omega$ satisfying $0\leq g_\alpha\leq 1, g_\alpha(\xi)=0$ and $g_\alpha=1$ on $\partial\Omega\setminus U_\alpha$.

Combining (\ref{thm_harmonic_eqn_2}) with the bound $\tau$ for $\varphi$, we obtain
\begin{equation}\label{thm_harmonic_eqn_3}
\vert \varphi(\zeta)-\varphi(\xi)\vert\preceq v_\alpha+2g_\alpha(\zeta)\tau
\end{equation}
where $\zeta\in\partial\Omega$. Let $G_\alpha$ be the scalar harmonic solution with boundary values $g_\alpha$. By the regularity of $\Omega$, we deduce that $G_\alpha\in C(\overline{\Omega}), G_\alpha\geq 0$, and $G_\alpha(\xi)=0$. With (\ref{thm_harmonic_eqn_3}) in mind, applying the comparison principle to the harmonic functions $x\mapsto v_\alpha+2G_\alpha(x)\tau\pm (h_\varphi(x)-\varphi(\xi))$ yields
\begin{equation}\label{thm_harmonic_eqn_4}
\vert h_\varphi(x)-\varphi(\xi)\vert\preceq v_\alpha+2G_\alpha(x)\tau
\end{equation}
for $x\in\overline{\Omega}$. 
 
For every $\alpha$ and every $\varepsilon>0$, by the continuity of $G_\alpha$ at $\xi$, one finds a neighborhood of $\xi$ in $\overline{\Omega}$ on which
\begin{equation*}
    \vert h_\varphi(x)-h_\varphi(\xi)\vert\preceq v_\alpha+\varepsilon \tau.
\end{equation*}
Notice that the net of bounds on the right-hand side of the last inequality, which is controlled by increasing $\alpha$ and decreasing $\varepsilon$, decreases to zero. Thus $h_\varphi$ is order continuous at $\xi$ and hence order continuous at every point of $\partial\Omega$.

Now let $x_0\in\Omega$, and choose a ball $B$, centered at $x_0$, with $\overline B\subset\Omega$. Let $P_B(x,\zeta)$ be its Poisson kernel, normalized with respect to surface measure $\sigma$. The vector-valued Poisson formula gives
\begin{equation*}
    h_\varphi(x)-h_\varphi(x_0)=\int_{\partial B}\bigl(P_B(x,\zeta)-P_B(x_0,\zeta)\bigr)h_\varphi(\zeta)\,d\sigma(\zeta).
\end{equation*}
Using (\ref{thm_harmonic_eqn_1}) and the lattice inequality for Bochner integrals, we get
\begin{equation*}
   \vert h_\varphi(x)-h_\varphi(x_0)\vert\preceq\left(\int_{\partial B}
\vert P_B(x,\zeta)-P_B(x_0,\zeta)\vert\,d\sigma(\zeta)
\right)\tau. 
\end{equation*}

The scalar factor tends to zero as $x\to x_0$ because the Poisson kernel is uniformly continuous in $\zeta$ when $x$ ranges over a smaller concentric ball. Hence, for every $\varepsilon>0$,
\begin{equation*}
    \vert h_\varphi(x)-h_\varphi(x_0)\vert\preceq\varepsilon \tau
\end{equation*}
near $x_0$. Since $\varepsilon \tau\downarrow0$ as $\varepsilon\downarrow 0$, this proves that $h_\varphi$ is order continuous at $x_0$. This completes the proof.
\end{proof}

We will also use the following version of the Gluing Lemma.

\begin{proposition}\label{Prop:Gluing}
    Let $\mathcal{E}$ be a Dedekind complete Banach lattice such that order continuous functionals separate points. Let $\Omega$ be a domain in $\mathbb{C}^n$ and $G$ an open subset of $\Omega$. Let $u\in psh(\Omega,\mathcal{E})$ and $v\in psh(G,\mathcal{E})$. If $v^*(z)\preceq u(z)$ for every $z\in \Omega\cap\partial G$, then $a\in psh(\Omega,\mathcal{E})$, where
\begin{align*}
    a(z)=\begin{cases}
        u(z)\curlyvee v(z), &\text{if } z\in G,\\
        u(z), &\text{if } z\in\Omega\setminus G.
    \end{cases}
\end{align*}   
\end{proposition}

\begin{proof}
Since $u$ and $v$ are order bounded, $\curlywedge_{\Omega}u\preceq a\preceq (\curlyvee_\Omega u)\curlyvee(\curlyvee_G v)$, and so the function $a$ is order bounded on $\Omega$. Lemma \ref{lim_dec} guarantees that $a$ is order upper semicontinuous on $G$ and on $\Omega\setminus\overline{G}$. For arbitrary $z\in\Omega\cap\partial G$ and $r>0$ with $B(z,r)\subset\Omega$, $M_r(a,z)=M_r(u,z)\curlyvee(\curlyvee_{w\in B(z,r)\cap G}v(w))$. By letting $r\downarrow 0$, we have $\overline{a}(z)=\overline{u}(z)\curlyvee v^*(z)=u(z)\curlyvee v^*(z)=u(z)=a(z)$. This shows that $a\in ousc(\Omega,\mathcal{E})$.

To show that $a$ belongs to $psh(\Omega,\mathcal{E})$, it is enough to show that $a$ is locally plurisubharmonic (cf. Proposition \ref{Prop:MaxPri}). If $z\in G$, choose $r_z>0$ such that $\overline{B}(z,r_z)\subset G$. For $\omega\in\mathbb{C}^n$ with $\vert \omega\vert<r_z$, we have $L(z,\omega)\subset\overline{B}(z,r_z)\subset G$. Then, as $u, v\preceq a$ on $G$, the monotonicity of the order integral yields
\begin{equation*}
    u(z), v(z)\preceq \int^o_{[0,2\pi]}a(z+e^{it}\omega)\frac{dt}{2\pi},
\end{equation*}
and hence 
\begin{equation*}
     a(z)=u(z)\curlyvee v(z)\preceq \int^o_{[0,2\pi]}a(z+e^{it}\omega)\frac{dt}{2\pi}.
\end{equation*}
If $z\in \Omega\setminus G$, choose $r_z>0$ such that $\overline{B}(z,r_z)\subset\Omega$. For $\omega\in\mathbb{C}^n$ with $\vert\omega\vert r_z$, we have $L(z,\omega)\subset\overline{B}(z,r_z)\subset\Omega$. Then $a(z)=u(z)$, and since $u\preceq a$ on $\Omega$, 
\begin{equation*}
    a(z)\preceq\int_{[0,2\pi]}^o a(z+e^{it}\omega)\frac{dt}{2\pi}.
\end{equation*}
Hence, for any $z\in\Omega$ and $\omega\in\mathbb{C}^n$ with $L(z,\omega)\subset\overline{B}(z,r_z)\subset\Omega$, 
\begin{equation}\label{local_submean_inq}
    a(z)\preceq\int_{[0,2\pi]}^o a(z+e^{it}\omega)\frac{dt}{2\pi}.
\end{equation}
For every $x'\in\mathcal{E}'_{n,+}$, $x'\circ a\in usc(\Omega)$. Thus, by Proposition \ref{Prop:MaxPri}($ii$), (\ref{local_submean_inq}) and (\ref{Prop_psh_eqn_1}) combined give $x'\circ a$ is locally plurisubharmonic on $\Omega$. We conclude by Proposition \ref{Prop:MaxPri} ($ii$) that $a$ is locally plurisubharmonic and hence $a\in psh(\Omega,\mathcal{E})$. 
\end{proof}

\begin{theorem}\label{thm:Perron env}
Let $\Omega$ be a bounded hyperconvex domain in $\mathbb{C}^n$ and $\mathcal{E}$ a Dedekind complete Banach lattice whose positive order continuous functionals separate points. Let $\varphi\in$ $o$-$C(\partial\Omega,\mathcal{E})$. 
\begin{compactenum}[\itshape (i)]
    \item $P\varphi$ is well-defined, $\overline{P\varphi}=(P\varphi)^*=P\varphi$ on $\Omega$, and $P\varphi$ belongs to $psh(\Omega,\mathcal{E})$.

\vspace{0.5cm}

    Suppose further $\varphi$ belongs to $C(\partial\Omega,\mathcal{E})$.
    \item $(P\varphi)^*$ belongs to $\mathcal{U}(\varphi)$ and it is maximal plurisubharmonic on $\Omega$.
    \item If $p\in\partial\Omega$ is a peak point, then $P\varphi(z)\xrightarrow[\text{}]{\text{o}}\varphi(p)$ as $z\in\Omega$, $z\to p$, and $(P\varphi)^*=\varphi$ on $\partial_S\Omega$.
\end{compactenum}
\end{theorem}

\begin{proof}
\begin{compactenum}[\itshape (i)]
    \item As $\varphi$ is order continuous on $\partial\Omega$, it is order bounded on $\partial \Omega$. Then the constant function $\curlywedge_{\partial\Omega}\varphi$ is in $\mathcal{U}(\varphi)$, so $\mathcal{U}(\varphi)$ is nonempty. By the Maximum Principle (Proposition \ref{Prop:MaxPri}($iii$)), every $u\in\mathcal{U}(\varphi)$ is order bounded above by $\curlyvee_{\partial\Omega}\varphi$. For that reason, the Perron-Bremermann envelope of $\varphi$, $P\varphi$ is well-defined and order bounded above on $\Omega$. The rest of the proof follows from Remark \ref{usc_reg_ousc} and Proposition \ref{prop_sup_psh}.
        
    \item Let $v\in \mathcal{U}(\varphi)$ be a competitor and $x'\in\mathcal{E}'_{n,+}$. By Proposition \ref{Prop:MaxPri}, $x'\circ v\in psh(\Omega)\cap usc(\overline{\Omega})$. Since $x'(v(z))\leq x'(\varphi(z))$ for every $z\in\partial\Omega$, the Maximum Principle for scalar functions yields $x'(v(z))\leq h_{x'\circ\varphi}(z)=x'(h_{\varphi}(z))$ for every $z\in\overline{\Omega}$. As $\mathcal{E}'_{n,+}$ determines the order on $\mathcal{E}$, we deduce that $v(z)\preceq h_\varphi(z)$ for every $z\in\overline{\Omega}$. Since $v\in\mathcal{U}(\varphi)$ is arbitrary, we conclude that $P\varphi(z)\preceq h_\varphi(z)$ for every $z\in\Omega$. We already know by Proposition \ref{Thm:Harmonic} that $h_{\varphi}$ is order continuous, so we have $(P\varphi)^*(z)\preceq h_{\varphi}(z)$ for every $z\in\overline{\Omega}$. In particular, $(P\varphi)^*(z)\preceq \varphi(z)$ for every $z\in\partial{\Omega}$. Hence, $(P\varphi)^*\in \mathcal{U}(\varphi)$, and as a result $(P\varphi)^*=P\varphi$ on $\Omega$.

    We use the Gluing Lemma (Proposition \ref{Prop:Gluing}) to show that $(P\varphi)^*$ is maximal. Let $G$ be a relatively compact open subset of $\Omega$. Let $v\in psh(G,\mathcal{E})$ be a function satisfying $v^*\preceq (P\varphi)^*$ on $\partial G$. Define the function
    \begin{align*}
        a(z)=\begin{cases}
            (P\varphi)^*(z)\curlyvee v(z), &\text{if } z\in G,\\
            (P\varphi)^*(z), &\text{if } z\in\overline{\Omega}\setminus G.
        \end{cases}
    \end{align*} 
    By Proposition \ref{Prop:Gluing}, $a\vert_\Omega$ belongs to $psh(\Omega,\mathcal{E})$. Since $\overline{G}\subset\Omega$ and $a=(P\varphi)^*$ near $\partial\Omega$, we have $a\in ousc(\overline{\Omega},\mathcal{E})$ and $a\preceq\varphi$ on $\partial\Omega$. This implies that $a\in\mathcal{U}(\varphi)$, and consequently $v\preceq a\preceq P\varphi=(P\varphi)^*$ on $G$. Therefore, $(P\varphi)^*$ is maximal plurisubharmonic on $\Omega$.

    \item Let $p\in\partial\Omega$ be a peak point and let $\omega\in psh(\Omega)\cap C(\overline{\Omega})$ satisfy $\omega(p)=0$, $\omega (z)<0$ for every $z\in\overline{\Omega}\backslash\{p\}$. For a sufficiently small $r>0$ such that $\partial\Omega\setminus B(p,r)\neq\varnothing$, let $B=B(p,r)$ and $m_r=\curlywedge_{\overline{B}\cap\partial{\Omega}}\varphi$. We note that $m_r\uparrow\varphi(p)$ as $r\downarrow0$, as $\varphi$ is order lower semicontinuous at $p$. Since $\partial\Omega\setminus B$ is compact, $\max_{\partial\Omega\setminus B}\omega<0$. Set
    \begin{align*}
        k_r=(\max_{\partial\Omega\backslash B}\omega)^{-1}(\curlywedge_{\partial\Omega}\varphi-m_r)\succeq 0,\quad v_r(z)=m_r+\omega(z)k_r, \quad z\in\overline{\Omega}.
    \end{align*}
    One can check that $v_r(\zeta)\preceq\varphi(\zeta)$ for any $\zeta\in\partial\Omega$, and $v_r\in psh(\Omega,\mathcal{E})\cap o$-$C(\overline{\Omega},\mathcal{E})$. Thus $v_r\in\mathcal{U}(\varphi)$ and $P\varphi(z)\succeq v_r(z)$ for every $z\in\Omega$. Then $(P\varphi)_*(p)\succeq v_r(p)=m_r\uparrow \varphi(p)$ as $r\to 0$, which yields $\varphi(p)\succeq(P\varphi)^*(p)\succeq(P\varphi)_*(p)\succeq\varphi(p)$. Thus, $(P\varphi)^*(p)=(P\varphi)_*(p)=\varphi(p)$ implying $P\varphi(z)\xrightarrow[\text{}]{\text{o}}\varphi(p)$ as $z\in\Omega$, $z\to p$.

    If $p\in\partial_S\Omega$, let $p_n\in\partial\Omega$ be peak points such that $p_n\to p$. For each $n$, $(P\varphi)^* (p_n)=\varphi (p_n)$. As $\varphi$ is order continuous on $\partial\Omega$, we have 
    \begin{equation*}
        \text{o -}\lim_{n\to\infty}\varphi(p_n)=\curlyvee_{n}\curlywedge_{m\geq n}\varphi(p_m)=\curlywedge_{n}\curlyvee_{m\geq n}\varphi(p_m)=\varphi(p).
    \end{equation*} 
    It follows immediately that
    \begin{equation*}
        \begin{split}
            \curlyvee_n\curlywedge_{m\geq n}(P\varphi)^* (p_m)&=\curlyvee_n\curlywedge_{m\geq n}\varphi (p_m)=\varphi(p)\\
            &=\curlywedge_n\curlyvee_{m\geq n}(P\varphi)^* (p_m)\preceq (P\varphi)^*(p)\preceq\varphi(p).
        \end{split}
    \end{equation*}
    Hence, $(P\varphi)^*(p)=\varphi(p)$. This completes the proof of part $(iii)$.
\end{compactenum} 
\end{proof}

\section*{Declarations}

\subsection*{Funding}
This research is supported by a T\"{U}B\.{I}TAK grant under grant number 123F356.

\subsection*{Conflict of Interest}
The authors declare that they have no known competing financial interests or personal relationships that could have appeared to influence the work reported in this paper.

\subsection*{Author Contributions}
All the co-authors have contributed equally in all aspects of the preparation of this submission.

\subsection*{Declaration of AI Assistance}
The authors used Google Gemini (Gemini 4 Neon) solely to improve the language and readability of this manuscript, and take full responsibility for its final content.

\end{document}